\documentclass[11pt,a4paper]{article}
\usepackage{amsmath,amssymb,amsthm,mathtools}
\usepackage{microtype}
\usepackage[margin=26mm]{geometry}
\usepackage[colorlinks=true,linkcolor=blue!45!black,citecolor=blue!45!black,urlcolor=blue!45!black]{hyperref}
\usepackage{xcolor}
\usepackage{enumitem}
\numberwithin{equation}{section}
\newtheorem{theorem}{Theorem}[section]
\newtheorem{lemma}[theorem]{Lemma}

\newtheorem{corollary}[theorem]{Corollary}
\newtheorem{remark}[theorem]{Remark}
\newcommand{\E}{\mathbb E}
\newcommand{\Pp}{\mathbb P}
\newcommand{\R}{\mathbb R}
\newcommand{\ind}{\mathbf 1}
\newcommand{\dd}{\mathrm d}
\newcommand{\BV}{\mathrm{BV}}

\newcommand{\st}{\xrightarrow{\mathrm{st}}}
\newcommand{\ucp}{\xrightarrow{\mathrm{ucp}}}
\newcommand{\rev}[1]{{\color{black}#1}}

\title{A stable central limit theorem for the discrete approximation\\
of occupation integrals with bounded-variation integrands}
\author{Mohamed Ben Alaya\footnote{Univ Rouen Normandie, CNRS, Normandie Univ, LMRS UMR 6085, F-76000 Rouen, France. Email: mohamed.ben-alaya@univ-rouen.fr},\quad Ahmed Kebaier\footnote{Laboratoire de Math\'ematiques et Mod\'elisation d'Evry, CNRS, UMR 8071, Universit\'e d'\'Evry Paris-Saclay, 91037, \'Evry, France.
Email: ahmed.kebaier@univ-evry.fr},\quad Hoang-Long Ngo\footnote{Department of Mathematics and Informatics, School of Mathematics and Computer Science, Hanoi  National University of Education, 136 Xuan  Thuy, Cau Giay, Hanoi, Vietnam. Email: ngolong@hnue.edu.vn},\quad Ngoc Khue Tran\footnote{Faculty of Mathematics and Informatics, Hanoi University of Science and Technology, 1 Dai Co Viet, Bach Mai, Hanoi, Vietnam. Email: khue.tranngoc@hust.edu.vn}}

\begin{document}
\maketitle

\begin{abstract}
For a one-dimensional nondegenerate diffusion $X$ observed on an equidistant grid, we identify the stable functional limit of the error of the left Riemann approximation to $\int_0^t f(X_s)\dd s$ for a bounded-variation integrand $f$. The normalization is $h^{-3/4}$, and the limit is a conditionally Gaussian martingale whose clock is a sum of local times at the jump points of $f$.
The universal variance constant is
$c_*=-\sqrt{2/\pi}\,\zeta(-1/2)=0.165869\ldots$.
 The argument uses an explicit Poisson corrector to combine the conditional bias and the martingale part of the error.
\end{abstract}

\section{Introduction}\label{sec:introduction}

Let $X=(X_t)_{0\leq t\leq T}$ be a one-dimensional diffusion and let
$f:\mathbb R\to\mathbb R$ be a measurable function. We are interested in
the  integral
$$     I_T(f)=\int_0^T f(X_s)\,\mathrm ds. $$
When $f=\mathbf 1_A$, this integral measures the time that the process spends in a set $A$. Such quantities arise, for example, when one needs to measure the duration of an excursion beyond a prescribed threshold, the time spent within a specified corridor, or the exposure of a system to a particular range of states. More generally, occupation integrals describe the empirical distribution of a diffusion along a finite trajectory. They are therefore relevant both to the evaluation of path-dependent functionals and to statistical inference based on continuous-time models.

In applications, the entire trajectory of $X$ is rarely observed. Instead, one typically has observations
$$
    X_{t_k},\qquad t_k=\frac{kT}{n},\quad k=0,\ldots,n.
$$
A natural estimator, requiring no knowledge of the coefficients of the
diffusion, is the left Riemann sum
$$
    \widehat I_n(f)
       =\frac{T}{n}\sum_{k=0}^{n-1}f(X_{t_k}).
$$
The main question is how accurately this statistic approximates $I_T(f)$, and, beyond a convergence rate, whether its suitably normalized error has a tractable limiting distribution. The latter is needed to quantify the uncertainty caused specifically by discrete observation of the path.

The regularity of $f$ has a decisive effect on this problem. For sufficiently smooth $f$, It\^o's formula and standard martingale arguments yield a stable central limit theorem at the usual $n^{-1}$ scale; see, for example, \cite{Altmeyer2021, Altmeyer2023}. These arguments do not apply directly to an indicator function. If $f=\mathbf 1_{[a,b]}$, the value of $f(X_s)$ can change abruptly when $X$ crosses either endpoint, including between two consecutive observations. The resulting error is governed by visits to neighborhoods of $a$ and $b$, and its asymptotic behavior is naturally linked to the local times of $X$ at these levels. The discrete approximation and fluctuation theory for diffusion local times developed by Jacod~\cite{Jacod1998} provides an important foundation for studying such boundary effects.

Ngo and Ogawa~\cite{NgoOgawa2011} initiated a direct study of the Riemann approximation to occupation times of one-dimensional diffusions. For deterministic sets that are finite unions of intervals, they proved that the error process, normalized by $n^{3/4}$, is $C$-tight. In the Brownian half-line case, they also established matching second-moment bounds, showing that the $n^{-3/4}$ scale is sharp in that setting. For symmetric $\alpha$-stable processes started at $0$, Altmeyer and Le Gu\'evel \cite{ALG22} later obtained the exact asymptotics of the $L^2$-error for the half-line $[0,\infty)$ at a fixed time. These results identify the correct fluctuation scale and, in this special case, the second moment of the error, but neither $C$-tightness nor second-moment asymptotics identifies the limiting process, its conditional variance, or the joint behavior of errors associated with different boundary levels.

The distinction between the original Riemann sum and a conditionally centered approximation is particularly important.
For a Brownian motion and a fixed half-line, Ngo and Ogawa also constructed an estimator using conditional expectations of the occupation time over each observation interval and proved a stable central limit theorem for that estimator~\cite{NgoOgawa2011}. The original Riemann error contains an additional predictable term. Although its tightness can be established at the $n^{3/4}$ scale, tightness does not show that the term vanishes or determine its joint limit with the martingale component. Their possible asymptotic covariance must therefore be accounted for before a central limit theorem for the uncorrected Riemann sum can be concluded. Moreover, the finite-union-of-intervals formulation does not by itself describe the error for a general function of bounded variation, whose Stieltjes derivative may have countably many atoms and a continuous component.

Subsequent studies have clarified other aspects of the approximation problem. Kohatsu-Higa, Makhlouf and Ngo~\cite{KMN2014} obtained strong and weak error estimates for integrals of nonsmooth functions
of one-dimensional diffusions.  Altmeyer \cite{Altmeyer2021} obtained $L^2$-error bounds under fractional Sobolev regularity, including the rate $n^{-3/4}$ for interval indicators in the Brownian case, and \cite{Altmeyer2023} proved stable central limit theorems at the  rate $n^{-1}$ by Fourier methods, for functions in $H^1$ or with comparable Fourier-Lebesgue regularity. An interval indicator belongs locally to $H^s$ only for $s<1/2$, so these limit theorems do not cover the case considered here

Ivanovs and Podolskij \cite[Theorem~3]{IvanovsPodolskij2022} proved a functional stable limit theorem at the rate $n^{3/4}$ for the conditional-mean estimator of the occupation time of a half-line by a linear Brownian motion; see also
\cite{AJP} for $\alpha$-stable L\'evy processes. There, the one-interval errors are martingale differences by construction. This structure is lost for the Riemann sum, the estimator used in practice when the coefficients are
unknown: its conditional bias is of the same order as the martingale part and is correlated with it, so that a different argument is needed.

Thus, these developments leave open the precise stable limit of the original Riemann error for discontinuous bounded-variation integrands under the diffusion assumptions considered here.

The purpose of this paper is to establish such a limit. Under suitable
nondegeneracy and regularity assumptions on a one-dimensional
diffusion
\begin{equation} \label{eqn:main}
    \mathrm dX_t=b(X_t)\,\mathrm dt+\sigma(X_t)\,\mathrm dW_t,
\end{equation}
we prove a functional stable central limit theorem for $n^{3/4}\bigl(\widehat I_n(f)-I_T(f)\bigr)$ when
$f\in BV(\mathbb R)$. The limit is conditionally Gaussian and is determined by the jumps of $f$ and the local times of $X$ at their locations. In particular, if $J_f$ denotes the set of jump points and $\Delta f(a)=f(a)-f(a-)$, its conditional variance at time $T$ has the form
$$
    T^{3/2}c_*
       \sum_{a\in J_f}
       \bigl(\Delta f(a)\bigr)^2
       \frac{L_T^a(X)}{\sigma(a)},
    \qquad
    c_*=-\sqrt{\frac{2}{\pi}}\,
             \zeta\!\left(-\frac12\right)>0,
$$
where $L^a(X)$ is the semimartingale local time normalized by Tanaka's formula. For an interval indicator, the two endpoints supply the two contributions to this variance. The continuous part of the Stieltjes measure $\mathrm df$ does not contribute at the $n^{3/4}$ scale. Consequently, this normalization gives a degenerate limit when $f$ is continuous and of bounded variation; a nondegenerate limit requires a jump at a level visited by $X$.

The main step in the proof is to solve a Poisson equation for the conditional one-interval error. The resulting corrector combines the predictable and martingale components of the Riemann error
into a single martingale approximation. Its predictable quadratic variation converges to a multiple of local time, while the cross-variations associated with distinct jump levels vanish.
This yields the stable limit and the explicit constant $c_*$.
A bounded-variation decomposition then extends the argument from
finitely many jumps to general $f\in BV(\mathbb R)$, and a Lamperti transformation together with a localized change of measure transfers the Brownian analysis to nondegenerate diffusions.

\section{Main result}

Fix $T>0$. Let $(\Omega,\mathcal F,\mathbb P)$ be a probability space carrying a Brownian motion $W$, and let $(\mathcal F_t)_{0\le t\le T}$ be the completed natural filtration of $W$. 
Throughout this paper, we suppose that 
\begin{equation}\label{eq:sde}
  \sigma\in C^1(\R),\ \sigma>0,\
  \|\sigma'\|_\infty<\infty,\text{ and }  |b(x)|\le K(1+|x|).
\end{equation}
We assume existence of a nonexplosive strong solution to equation \eqref{eqn:main}. If $X_0$ is independent of $W$ and is $\mathcal F_0$-measurable, the same statement follows by conditioning on $X_0$ (with stability relative to $\sigma(X_0)\vee\mathcal F_T$); throughout the proof we take $x_0$ deterministic for simplicity.

Let $h=T/n$, and observe $X$ at $t_k=kh$, $0\le k\le n$.
Denote by $L_t^a(X)$ the \emph{semimartingale} local time normalized by Tanaka's
formula
\begin{equation*}
 |X_t-a|=|X_0-a|+\int_0^t\operatorname{sgn}(X_s-a)\dd X_s+L_t^a(X).
\end{equation*}
For a right-continuous representative $f\in\BV(\R)$, write
\begin{equation}\label{eq:stieltjes}
 f(x)=f(-\infty)+\int_\R \ind_{\{x\ge a\}}\,\mu(\dd a),
 \qquad \mu=\dd f,\quad |\mu|(\R)<\infty,
 \qquad J_f=\{a:\mu(\{a\})\ne0\}.
\end{equation}
Set $\Delta f(a)=\mu(\{a\})=f(a)-f(a-)$ and define the observable, continuous-in-$t$ interpolated sum
\begin{equation}\label{eq:estimator}
 A_t^h(f)=h\sum_{k=0}^{\lfloor t/h\rfloor-1} f(X_{kh})
       +(t-h\lfloor t/h\rfloor)f(X_{h\lfloor t/h\rfloor}),
 \qquad I_t(f)=\int_0^t f(X_s)\dd s.
\end{equation}
At $t=T$, the interpolation term is zero. For a non-right-continuous version of $f$, modifying its values at its deterministic jump points does not change the limit: the grid evaluations away from $t=0$ almost surely avoid these points, and the contribution of $t=0$ is $O(h)$.
The step estimator $h\sum_{k=0}^{\lfloor t/h\rfloor}f(X_{kh})$ used in \cite{NgoOgawa2011} differs uniformly from \eqref{eq:estimator} by at most $2h\|f\|_\infty$ and therefore has the same limit (in the Skorokhod space).

We can now state the main result of this paper. 
\begin{theorem}\label{thm:main}
Under \eqref{eq:sde}--\eqref{eq:estimator}, on a suitable extension probability space $(\widetilde{\Omega}, \widetilde{\mathcal F}, \widetilde{\mathbb P})$ carrying
independent standard Brownian motions $(V^a)_{a\in J_f}$ independent of the
original diffusion filtration,
\begin{equation}\label{eq:main}
 \left(h^{-3/4}\{A_t^h(f)-I_t(f)\}\right)_{0\le t\le T}
 \st
 (Z_t)_{0\le t\le T}
 \quad\text{in }C([0,T]),
\end{equation}
where the convergence is stable with respect to $\mathcal F_T$, and 
\begin{equation*}
\begin{aligned}
&Z_t=\sqrt{c_*}\sum_{a\in J_f}\Delta f(a)
 V^a_{\,L_t^a(X)/\sigma(a)},\\
 &c_*
 =-\sqrt{\frac2\pi}\,\zeta\!\left(-\frac12\right)
 =\frac{\sqrt{2/\pi}}{4\pi}\,
                \zeta\!\left(\frac32\right)
 =0.165869209313\ldots>0.
\end{aligned}
\end{equation*}
In particular the conditional covariance of the limit is
\begin{equation}\label{eq:cov}
 \widetilde\E[Z_s Z_t\mid\mathcal F_T]
 =c_*\sum_{a\in J_f}(\Delta f(a))^2
       \frac{L_{s\wedge t}^a(X)}{\sigma(a)}.
\end{equation}
The series in \eqref{eq:main} converges in conditional $L^2$ and has a continuous version. With the normalization $n^{3/4}$ for $t_k=kT/n$, the right-hand side of \eqref{eq:main} must be multiplied by
$T^{3/4}$.
\end{theorem}

\begin{corollary}
\label{cor:studentized}
Let
$$
 V_T=c_*\sum_{a\in J_f}(\Delta f(a))^2
          \frac{L_T^a(X)}{\sigma(a)}.
$$
Suppose that a nonnegative statistic $\widehat V_h$, computed from the observations, satisfies $\widehat V_h\xrightarrow{\Pp}V_T$.
Define the following ratio arbitrarily on $\{\widehat V_h=0\}$.
For every bounded $\mathcal F_T$-measurable random variable $H$ and every bounded continuous function $\varphi$,
\begin{equation}\label{eq:studentized}
 \E\!\left[H\ind_{\{V_T>0\}}
  \varphi\!\left(\frac{h^{-3/4}\{A_T^h(f)-I_T(f)\}}
                       {\sqrt{\widehat V_h}}\right)\right]
 \longrightarrow
 \E[H\ind_{\{V_T>0\}}]\,\E[\varphi(N)],
 \qquad N\sim N(0,1).
\end{equation}
If $\Pp(V_T>0)=1$, the ratio therefore converges stably to a standard normal random variable independent of $\mathcal F_T$.

For $0<\gamma<1$, let
$$
 \mathcal C_h=\left[
  A_T^h(f)-z_{1-\gamma/2}h^{3/4}\sqrt{\widehat V_h},\,
  A_T^h(f)+z_{1-\gamma/2}h^{3/4}\sqrt{\widehat V_h}
 \right],
$$
where $z_{1-\gamma/2}$ is the $(1-\gamma/2)$-quantile of
$N(0,1)$. If $\Pp(V_T>0)=1$, then
$\Pp(I_T(f)\in\mathcal C_h)\to1-\gamma$.
If $0<\Pp(V_T>0)<1$, then
$$
 \Pp(I_T(f)\in\mathcal C_h\mid V_T>0)
 \longrightarrow1-\gamma.
$$
\end{corollary}

\begin{proof}
By Theorem~\ref{thm:main} and stable Slutsky convergence, the normalized error and $\widehat V_h$ converge jointly and stably to $(Z_T,V_T)$. Conditional on $\mathcal F_T$ and on
$\{V_T>0\}$, $Z_T/\sqrt{V_T}$ has the standard normal law by \eqref{eq:cov}. Apply the continuous mapping argument first on $\{V_T>\delta\}$ and then let $\delta\downarrow0$; the contribution
of $\{0<V_T\le\delta\}$ tends to zero. This proves \eqref{eq:studentized}. Finally, the standard normal law puts no mass at $\pm z_{1-\gamma/2}$, so the same argument gives
$$
 \Pp(I_T(f)\in\mathcal C_h,\ V_T>0)
 \longrightarrow(1-\gamma)\Pp(V_T>0).
$$
Dividing by $\Pp(V_T>0)$ proves the conditional assertion when this probability is positive.
\end{proof}

\begin{remark} \label{rem:variance-estimate}
We can propose a feasible variance estimate as follows. 
Suppose first that $J_f$ is finite. Choose
$\varepsilon_h\downarrow0$ such that
$h/\varepsilon_h\to0$; for instance,
$\varepsilon_h=h^{1/2}$. For each $a\in J_f$, set
\begin{align*}
 K_{h,a}
   &=\sum_{k=0}^{n-1}\ind_{\{|X_{kh}-a|\le\varepsilon_h\}},
 &\widehat\lambda_h(a)
   &=\frac{hK_{h,a}}{2\varepsilon_h},\\
 \widehat\sigma_h(a)^2
   &=\frac{\sum_{k=0}^{n-1}
       \ind_{\{|X_{kh}-a|\le\varepsilon_h\}}
       (X_{(k+1)h}-X_{kh})^2}{hK_{h,a}}
 &&(K_{h,a}>0).
\end{align*}
Take the nonnegative square root and set $\widehat\sigma_h(a)=0$ when $K_{h,a}=0$.
We verify consistency without applying Theorem~\ref{thm:main} to an $h$-dependent interval.

Fix $a$ and put $Y_t=X_{Tt}-a$ for $0\le t\le1$.
Then $L_1^0(Y)=L_T^a(X)$ in the Tanaka normalization, and the diffusion coefficient of $Y$ at zero equals
$\rho_a=\sqrt T\,\sigma(a)$. Let $u_n=\varepsilon_h^{-1}$ with $h=T/n$.
The assumptions $\varepsilon_h\to0$ and
$h/\varepsilon_h\to0$ imply $u_n\to\infty$ and
$u_n/n\to0$. Apply \cite[Theorem~1.1]{Jacod1998}, after localization if needed, to
$ \phi_0(x,y)=\frac{T}{2}\ind_{\{|x|\le1\}}$ and $ \phi_2(x,y)=\frac{y^2}{2}\ind_{\{|x|\le1\}}.$
Both kernels satisfy the integrability hypothesis of that theorem.
In its notation, for $j=0,2$,
$$
 \frac{u_n}{n}\sum_{k=0}^{n-1}
 \phi_j\!\left(u_nY_{k/n},
      \sqrt n\,(Y_{(k+1)/n}-Y_{k/n})\right)
 \xrightarrow{\Pp}
 \frac{L_1^0(Y)}{\rho_a}
 \int_{\R}\E[\phi_j(\rho_a x,\rho_a Z)]\,\dd x,
 \qquad Z\sim N(0,1).
$$
The left-hand sides for $j=0$ and $j=2$ are respectively
$\widehat\lambda_h(a)$ and
$\widehat\lambda_h(a)\widehat\sigma_h(a)^2$.
Moreover,
$$
 \frac1{\rho_a}\int_{\R}
     \E[\phi_0(\rho_a x,\rho_a Z)]\,\dd x
       =\frac{T}{\rho_a^2}=\frac1{\sigma(a)^2},
 \qquad
 \frac1{\rho_a}\int_{\R}
     \E[\phi_2(\rho_a x,\rho_a Z)]\,\dd x=1.
$$
Consequently,
$$
 \widehat\lambda_h(a)\xrightarrow{\Pp}
     \frac{L_T^a(X)}{\sigma(a)^2},
 \qquad
 \widehat\lambda_h(a)\widehat\sigma_h(a)^2
      \xrightarrow{\Pp}L_T^a(X).
$$
Since both statistics are nonnegative, the continuous mapping
theorem yields, without restricting to $\{L_T^a(X)>0\}$,
$$
 \widehat\lambda_h(a)\widehat\sigma_h(a)
 =\sqrt{\widehat\lambda_h(a)
      [\widehat\lambda_h(a)\widehat\sigma_h(a)^2]}
 \xrightarrow{\Pp}\frac{L_T^a(X)}{\sigma(a)}.
$$
It follows that the observable statistic
$\widehat V_h=c_*\sum_{a\in J_f}(\Delta f(a))^2  \widehat\sigma_h(a)\widehat\lambda_h(a)$ converges in probability to $V_T$. In particular, no unconditional convergence of $\widehat\sigma_h(a)$ on $\{L_T^a(X)=0\}$ is needed.

For countably many jumps, Corollary~\ref{cor:studentized} applies to any consistent estimator of $V_T$; truncating the atom sum additionally requires control of the estimation tail.
\end{remark}

\begin{remark}\label{rem:interval}
For $f=\ind_{[a,b]}$, the two jumps are $+1$ at $a$ and $-1$ at $b$; values at the endpoints have no effect on the limit. Thus, conditionally on $X$,
$$
 Z_T\sim N\!\left(0,c_*\left\{
   \frac{L_T^a(X)}{\sigma(a)}+
   \frac{L_T^b(X)}{\sigma(b)}\right\}\right).
$$
For a continuous $\BV$ function $f$, $J_f=\varnothing$ and $h^{-3/4}\{A^h(f)-I(f)\}\ucp0$: the $3/4$ normalization is then \emph{degenerate}. The limit is nondegenerate if there is an accessible jump level with positive local time with positive probability.
\end{remark}

\begin{remark}\label{rem:L2} 
Let $X=B$ be a Brownian motion started at $x_0$ and let $f=\mathbf 1_{[a,\infty)}$. Theorem~\ref{thm:main} and the uniform moment bound \eqref{eq:uniform}
give
\begin{equation}
 \lim_{h\to 0}h^{-3/2}\,\mathbb E\big[(A^h_T(f)-I_T(f))^2\big]
 =c_*\,\mathbb E\big[L^a_T(B)\big],\qquad a,x_0\in\mathbb R .
\end{equation}
For $a=x_0$ the limit equals $-\frac{2}{\pi}\zeta(-\frac12)\sqrt T$. This agrees with the case $\alpha=2$ of \cite[Theorem~3]{ALG22}, whose right-hand side should carry an additional factor $1/4$, as follows from the exact
identity for $V_{T,n}$ in their proof \cite[p.~2868]{ALG22}. These second-moment asymptotics are thus a consequence of Theorem~\ref{thm:main}, but they do not imply it: they determine neither the limiting distribution, which is mixed Gaussian, nor the functional and stable character of the convergence.
\end{remark}

\section{Proof}
We first prove Theorem \ref{thm:main} for the case that $X$ is a Brownian motion and $f$ is the indicator function of the interval $[0, +\infty)$. 
\subsection{Poisson equation}
We first take $X=B$, a standard Brownian motion started at a deterministic point.  Let $H(y)=\mathbf 1_{\{y\geq 0\}}$, and let $P_u\varphi(y)=\mathbb E[\varphi(y+\beta_u)],
     u\geq 0,$
be the Brownian semigroup. Here $\beta$ is a standard Brownian motion and $P_0$ is the identity operator. Let 
\begin{align}\label{defF} F(y,\beta)
       =H(y)-\int_0^1H(y+\beta_u)\,\mathrm du,
  \end{align}     
and 
\begin{align}\label{defg} g(y)=\mathbb E[F(y,\beta)]
         =H(y)-\int_0^1P_uH(y)\,\mathrm du.
      \end{align}   
Writing $\Phi$ for the standard normal distribution function, we
have, for $u>0$,
$$
    P_uH(y)
      =\mathbb P(y+\beta_u\geq 0)
      =\Phi\!\left(\frac{y}{\sqrt u}\right).
$$
Consequently, for $y\neq 0$,
\begin{equation*}
    g(y)
      =\operatorname{sgn}(y)
         \int_0^1
         \left[
           1-\Phi\!\left(\frac{|y|}{\sqrt u}\right)
         \right]\mathrm du.
\end{equation*}
In particular, $g$ is odd away from the origin. At the origin, our convention $H(0)=1$ gives $g(0)=1/2$; its value at this single point does not affect any Lebesgue integral.

The function $g$ has moments of every nonnegative order. Indeed, if $Z$ is standard normal, then Tonelli's theorem and the change of variables $y=\sqrt u\,x$ give, for $q\geq 0$,
\begin{align*}
 \int_{\mathbb R}|y|^q|g(y)|\,\mathrm dy
 &=2\int_0^1\int_0^\infty
       y^q\left[1-\Phi\!\left(\frac y{\sqrt u}\right)\right]
       \mathrm dy\,\mathrm du                                      \\
 &=\frac{4}{q+3}
       \int_0^\infty x^q[1-\Phi(x)]\,\mathrm dx                    \\
 &=\frac{4}{(q+1)(q+3)}
       \mathbb E[(Z_+)^{q+1}]
 <\infty.
\end{align*}
Its oddness away from zero therefore implies
$\int_{\mathbb R}g(y)\,\mathrm dy=0$. This cancellation is important:
it permits a bounded solution of the discrete Poisson equation
below.

\begin{lemma}\label{lem:corrector}
There exists a bounded function $U$ of finite total variation such that
\begin{equation}\label{eq:poisson}
    (P_1-I)U=g
    \qquad\text{at every }y\in\mathbb R.
\end{equation}
It can be chosen so that
$$
    U(-\infty)=\frac14,
    \qquad
    U(+\infty)=-\frac14.
$$
More precisely, with the Fourier convention
$$
    \widehat v(\xi)
       =\int_{\mathbb R}e^{-i\xi y}v(y)\,\mathrm dy,
$$
put $z=\xi^2/2$ and define $w$ by
\begin{equation}\label{eq:fourier}
    \widehat w(\xi)
       =\frac1z-\frac1{e^z-1}
       \quad(\xi\neq 0),
    \qquad
    \widehat w(0)=\frac12.
\end{equation}
Then $w$ is real, even and integrable, and one possible corrector is
\begin{equation}\label{eq:U-explicit}
    U(y)=\frac14-H(y)+\int_{-\infty}^y w(v)\,\mathrm dv.
\end{equation}
\end{lemma}

\begin{proof}
We give the details of the construction and then verify the Poisson equation, including its value at the origin.
First, we show that the apparent singularity in
$\widehat w$ is removable. Indeed, as $z\downarrow0$, the Taylor expansion
$$
    \frac1{e^z-1}
       =\frac1z-\frac12+\frac z{12}+O(z^3)
$$
shows that
$$
    \widehat w(\xi)
       =\frac12-\frac z{12}+O(z^3).
$$
Thus $\widehat w$ extends smoothly across $\xi=0$, with value
$1/2$. At the other end of the Fourier domain,
$$
    \widehat w(\xi)
       =\frac{2}{\xi^2}
          +O\!\left(e^{-\xi^2/2}\right)
       \qquad (|\xi|\longrightarrow\infty).
$$
These expansions, together with their derivatives, show that
$\widehat w$, $(\widehat w)'$, and
$(\widehat w)''$ belong to $L^1(\mathbb R)$.

Next, we show that  $w$ is integrable and $U$ has bounded variation. Indeed,  by Fourier inversion:
$    w(y)=\frac1{2\pi}
          \int_{\mathbb R}
             e^{i\xi y}\widehat w(\xi)\,\mathrm d\xi.$
Since $\widehat w$ is real and even, so is $w$. Fourier inversion
gives
$    |w(y)|
       \leq \frac{\|\widehat w\|_{L^1}}{2\pi}.$
For $y\neq0$, two integrations by parts give
$   w(y)
       =-\frac1{2\pi y^2}
          \int_{\mathbb R}
             e^{i\xi y}(\widehat w)''(\xi)\,\mathrm d\xi.$
The boundary terms vanish because $\widehat w$ and its first
derivative tend to zero at infinity. Hence
$$
    |w(y)|\leq \frac{C}{1+y^2},
    \qquad y\in\mathbb R.
$$
In particular, $w\in L^1(\mathbb R)$, and the Fourier convention above yields
$   \int_{\mathbb R}w(y)\,\mathrm dy
       =\widehat w(0)=\frac12.$
The distributional derivative of the function in
\eqref{eq:U-explicit} is
$   U'=-\delta_0+w(y).$
It follows that $U$ is bounded and
$$
    \operatorname{TV}(U)
       =1+\int_{\mathbb R}|w(y)|\,\mathrm dy<\infty.
$$
Using $\int w=1/2$ in \eqref{eq:U-explicit} also gives
$   U(-\infty)=\frac14,
    \
    U(+\infty)=\frac14-1+\frac12=-\frac14.$

Next, we verification of the Poisson equation in the sense of distributions.
Let   $ p_u(y)=\frac1{\sqrt{2\pi u}}
           \exp\!\left(-\frac{y^2}{2u}\right)$ for $u>0.$
Because $H'=\delta_0$ and $(P_uH)'=p_u$ in the sense of distributions,
$  g'=\delta_0-\int_0^1p_u\,\mathrm du.$
With $z=\xi^2/2$ and $\widehat{p_u}(\xi)=e^{-uz}$, this gives
\begin{equation*}
    \widehat{g'}(\xi)
      =1-\int_0^1e^{-uz}\,\mathrm du
      =1-\frac{1-e^{-z}}z.
\end{equation*}
On the other hand, \eqref{eq:fourier} gives
\begin{align*}
    \widehat{U'}(\xi)
       &=-1+\widehat w(\xi)=-1+\frac1z-\frac1{e^z-1}=\frac1z-\frac1{1-e^{-z}}.
\end{align*}
Since $P_1$ is convolution with $p_1$, we obtain
\begin{align*}
    \widehat{\bigl((P_1-I)U\bigr)'}(\xi)
       &=(e^{-z}-1)\widehat{U'}(\xi)=(e^{-z}-1)
           \left(\frac1z-\frac1{1-e^{-z}}\right)=1-\frac{1-e^{-z}}z
        =\widehat{g'}(\xi).
\end{align*}
Thus $(P_1-I)U-g$ has zero distributional derivative and is a constant almost everywhere. As $y\to+\infty$, boundedness and the limit of $U$ imply $P_1U(y)-U(y)\to0$; also $g(y)\to0$. The constant is therefore zero.

The distributional argument establishes the equality almost everywhere. Both sides are continuous on each of $(-\infty,0)$ and $(0,\infty)$, so it establishes \eqref{eq:poisson} at every $y\neq0$. At $y=0$, evenness of $w$
and $\int w=1/2$ give
$   \int_{-\infty}^0w(v)\,\mathrm dv=\frac14,
    \
    U(0)=\frac14-1+\frac14=-\frac12.$
Moreover, \eqref{eq:U-explicit} shows that
$U(-y)=-U(y)$ for $y\neq0$. Symmetry of the standard Gaussian
therefore gives $P_1U(0)=0$. Since $g(0)=1/2$,
$$
    (P_1-I)U(0)
       =0-\left(-\frac12\right)
       =\frac12=g(0).
$$
This proves \eqref{eq:poisson} at every point.
\end{proof}

\begin{remark}
Let $B_k$ be the Brownian motion observed at integer times in
the rescaled, one-cell problem. Since
$\mathbb E[U(B_{k+1})\mid B_k]=P_1U(B_k)$, the Poisson equation gives
the exact decomposition
$$
 \sum_{k=0}^{m-1}g(B_k)
   =U(B_m)-U(B_0)
    -\sum_{k=0}^{m-1}
       \bigl\{U(B_{k+1})-P_1U(B_k)\bigr\}.
$$
The last sum is a martingale. Because $U$ is bounded, the boundary term vanishes after multiplication by the CLT normalization $m^{-1/4}$. The predictable error thus contributes another martingale at the relevant scale. Its increments can be correlated with the martingale increments arising from the within-cell error; the variance of the full Riemann error must be computed after combining them.
\end{remark}

\subsection{Stable central limit theorem for Brownian motion} 
In the following, we consider the martingale decomposition of the Riemann error.
	Fix a level $a\in\mathbb R$ and a mesh size $h>0$. For each
	$k\geq0$, define the rescaled path on the $k$-th grid cell by
	$$
	\beta^{(k)}_u
	:=\frac{B_{kh+uh}-B_{kh}}{\sqrt h},
	\qquad 0\leq u\leq1,
	$$
	and set
	$$
	Y_k^a:=\frac{B_{kh}-a}{\sqrt h}.
	$$
	Each $\beta^{(k)}$ is a standard Brownian motion on $[0,1]$.	The paths $\beta^{(k)}$ are independent of one another, and	$\beta^{(k)}$ is independent of $\mathcal F_{kh}$. Moreover,
	\begin{equation}\label{eq:Y-recursion}
	Y_{k+1}^a=Y_k^a+\beta^{(k)}_1.
	\end{equation}
	Since $H(\sqrt h\,y)=H(y)$, the approximation error on one	complete grid cell has the exact representation
	\begin{align*}
	&hH(B_{kh}-a)
	-\int_{kh}^{(k+1)h}H(B_s-a)\,\mathrm ds \\
	&\qquad
	=h\left[
	H(Y_k^a)-\int_0^1H(Y_k^a+\beta^{(k)}_u)\,\mathrm du
	\right]
	=hF(Y_k^a,\beta^{(k)}).
	\end{align*}
	Consequently, at a grid time $t=mh$,
	\begin{equation}\label{eq:error-sum}
	h^{-3/4}
	\bigl\{A_{mh}^h(H(\cdot-a))
	-I_{mh}(H(\cdot-a))\bigr\}
	=h^{1/4}\sum_{k=0}^{m-1}F(Y_k^a,\beta^{(k)}).
	\end{equation}
	
	Let $U$ be the bounded solution of the Poisson equation	$(P_1-I)U=g$. Define the two centered one-cell terms
	$$
	\varepsilon_k
	:=F(Y_k^a,\beta^{(k)})-g(Y_k^a),
	\qquad
	\eta_k
	:=U(Y_{k+1}^a)-P_1U(Y_k^a).
	$$
	Conditionally on $\mathcal F_{kh}$, the path $\beta^{(k)}$ is	a fresh Brownian motion. Thus
	$	\mathbb E[\varepsilon_k\mid\mathcal F_{kh}]=0,
	\
	\mathbb E[\eta_k\mid\mathcal F_{kh}]=0,$
	where the second equality also follows from	\eqref{eq:Y-recursion}. Both $\varepsilon_k$ and $\eta_k$	are therefore martingale differences with respect to the grid filtration $(\mathcal F_{kh})_{k\geq0}$.
	
	The Poisson equation identifies the sum of the conditional means:
	\begin{align}
	\sum_{k=0}^{m-1}g(Y_k^a)
	&=\sum_{k=0}^{m-1}
	\bigl\{P_1U(Y_k^a)-U(Y_k^a)\bigr\} =\sum_{k=0}^{m-1}
	\bigl\{U(Y_{k+1}^a)-U(Y_k^a)-\eta_k\bigr\} \notag\\
	&=U(Y_m^a)-U(Y_0^a)-\sum_{k=0}^{m-1}\eta_k.
	\label{eq:predictable-corrector}
	\end{align}
	Hence, if
	\begin{equation}\label{eq:m}
	m(y,\beta)
	:=F(y,\beta)-g(y)
	-\bigl\{U(y+\beta_1)-P_1U(y)\bigr\},
	\end{equation}
	then $\mathbb E[m(y,\beta)]=0$ for every fixed $y$, and
	$$
	m(Y_k^a,\beta^{(k)})=\varepsilon_k-\eta_k.
	$$
	In particular,
	$$
	M_t^{h,a}
	:=h^{1/4}
	\sum_{k=0}^{\lfloor t/h\rfloor-1}
	m(Y_k^a,\beta^{(k)})
	$$
		is a martingale on the grid. Substituting
	\eqref{eq:predictable-corrector} into \eqref{eq:error-sum}
	gives the exact identity
	\begin{equation}\label{eq:decomp}
	h^{-3/4}
	\bigl\{A_{mh}^h(H(\cdot-a))
	-I_{mh}(H(\cdot-a))\bigr\}
	=M_{mh}^{h,a}
	+h^{1/4}\bigl\{U(Y_m^a)-U(Y_0^a)\bigr\}.
	\end{equation}
	Because $U$ is bounded, the last term is bounded in 	absolute value by $2\|U\|_\infty h^{1/4}$, uniformly over all grid times $mh\leq T$.
	
For completeness, let $t=mh+r$, where $0\leq r<h$. With the interpolation in the definition of $A^h$, the additional error from the incomplete grid cell is
	$$
	R_t^{h,a}
	:=h^{-3/4}
	\left\{rH(B_{mh}-a)
	-\int_{mh}^{mh+r}H(B_s-a)\,\mathrm ds\right\}.
	$$
	Since $H$ takes values in $\{0,1\}$,
	$$
	\sup_{0\leq t\leq T}|R_t^{h,a}|\leq h^{1/4}.
	$$
	Thus, at arbitrary times, the normalized error equals
	$M_t^{h,a}$ plus a remainder whose uniform absolute value is at
	most $(2\|U\|_\infty+1)h^{1/4}$.
	
The conditional-mean term $g(Y_k^a)$ has not been discarded: equation \eqref{eq:predictable-corrector} converts its sum into 	the martingale differences $-\eta_k$, up to a negligible boundary term. Since $\varepsilon_k$ and $\eta_k$ depend on the same path $\beta^{(k)}$, their covariance must be retained when computing the limiting variance of $M^h$.

Next, we consider the convergence of the bracket of $M^{h,a}$. 
\begin{lemma}\label{lem:brackets}
Let $F(y,\beta)$, $g(y)$ and $m(y,\beta)$ be the functions defined by \eqref{defF}, \eqref{defg} and \eqref{eq:m}, respectively. Let $U$ be the bounded function of finite total variation which satisfies \eqref{eq:poisson}. Define
$$
 q(y)=\E[m(y,\beta)^2],
 \quad
 r(y)=\E[m(y,\beta)\beta_1].
$$
Then $q$ is bounded and belongs to $L^1(\R)$, and $r$ belongs to
$L^1(\R)$.

Let $Y_k^a=(B_{kh}-a)/\sqrt h$, and let
$$
 M_t^{h,a}
 =h^{1/4}\sum_{k=0}^{\lfloor t/h\rfloor-1}
       m(Y_k^a,\beta^{(k)}).
$$
Relative to the grid filtration
$\mathcal G_t^h=\mathcal F^B_{\lfloor t/h\rfloor h}$,
\begin{equation}\label{eq:qv}
 \langle M^{h,a}\rangle_t
 =\sqrt h\sum_{k=0}^{\lfloor t/h\rfloor-1}q(Y_k^a)
 \xrightarrow{\mathrm{ucp}}c_* L_t^a(B),
 \qquad c_*=\int_{\R}q(y)\,\mathrm dy.
\end{equation}
For $a\ne b$,
$\langle M^{h,a},M^{h,b}\rangle
 \xrightarrow{\mathrm{ucp}}0$.
Moreover, writing $B_t^h=B_{\lfloor t/h\rfloor h}$,
$$
 \langle M^{h,a},B^h\rangle_t
 \xrightarrow{\mathrm{ucp}}0.
$$
\end{lemma}

\begin{proof}
We proceed in four steps.

\noindent 
\emph{Step 1:} We show  spatial integrability of $q$.
Since $H$ takes values in $\{0,1\}$, we have $|F|\leq 1$ and
$|g|\leq 1$. Also, $ |U(y+\beta_1)-P_1U(y)|\leq 2\|U\|_\infty.
$ Hence $m$ and $q$ are bounded.

To establish integrability, we first use Jensen's inequality:
$$
 F(y,\beta)^2
 \leq \int_0^1
      |H(y)-H(y+\beta_u)|^2\,\mathrm du.
$$
For each $z\in\R$, the two indicator functions $H(y)$ and
$H(y+z)$ differ on an interval of length $|z|$. Therefore
$$
 \int_\R |H(y)-H(y+z)|^2\,\mathrm dy=|z|,
$$
and Tonelli's theorem gives
\begin{equation*}
 \int_\R \E[F(y,\beta)^2]\,\mathrm dy
 \leq \int_0^1\E[|\beta_u|]\,\mathrm du
 =\frac23\sqrt{\frac{2}{\pi}}<\infty.
\end{equation*}
Because $g=\E [F]$, Jensen's inequality also implies
\begin{equation*}
 \int_\R g(y)^2\,\mathrm dy
 \leq \int_\R\E[F(y,\beta)^2]\,\mathrm dy<\infty.
\end{equation*}

Set $A(y,\beta)=U(y+\beta_1)-P_1U(y)$. Since
$P_1U(y)=\E[U(y+\beta_1)]$, the variance is no larger than
the mean-square distance to the particular constant $U(y)$:
$$
 \E[A(y,\beta)^2]
 \leq \E[|U(y+\beta_1)-U(y)|^2].
$$
The boundedness of $U$ and the translation inequality for a
function of bounded variation yield
$$
 |U(y+z)-U(y)|^2
 \leq 2\|U\|_\infty |U(y+z)-U(y)|,
 \qquad
 \int_\R|U(y+z)-U(y)|\,\mathrm dy
 \leq \operatorname{TV}(U)|z|.
$$
Consequently,
\begin{equation*}
 \int_\R\E[A(y,\beta)^2]\,\mathrm dy
 \leq 2\|U\|_\infty\operatorname{TV}(U)
       \E[|\beta_1|]<\infty.
\end{equation*}
The identity $m=F-g-A$ and
$(x+y+z)^2\leq 3(x^2+y^2+z^2)$ now show that
$\int_\R q(y)\,\mathrm dy<\infty$.

\noindent 
\emph{Step 2:} We show the spatial integrability of $r$.
The terms $g(y)$ and $P_1U(y)$ are deterministic, whereas
$\E[\beta_1]=0$. Thus
$$
 r(y)
 =\E[F(y,\beta)\beta_1]
  -\E\bigl[(U(y+\beta_1)-U(y))\beta_1\bigr].
$$
As $|F(y,\beta)|\leq
\int_0^1|H(y)-H(y+\beta_u)|\,\mathrm du$, Tonelli's theorem gives
$$
 \int_\R\E[|F(y,\beta)\beta_1|]\,\mathrm dy
 \leq \int_0^1\E[|\beta_1|\,|\beta_u|]\,\mathrm du
 \leq \int_0^1\sqrt{u}\,\mathrm du
 =\frac23.
$$
Applying the bounded-variation translation inequality once more,
$$
 \int_\R
 \E\bigl[|\beta_1|\,|U(y+\beta_1)-U(y)|\bigr]\,\mathrm dy
 \leq \operatorname{TV}(U)\E[\beta_1^2]
 =\operatorname{TV}(U).
$$
In particular,
\begin{equation}\label{eq:r-L1}
 \|r\|_{L^1}
 \leq \frac23+\operatorname{TV}(U)<\infty.
\end{equation}
Since $m$ is uniformly bounded, $r$ is bounded as well.

\emph{Step 3:}
Conditionally on $\mathcal F^B_{kh}$, the Brownian path $\beta^{(k)}$ is independent of the past and has the same law as $\beta$. Moreover, $\E[m(y,\beta)]=0$. Thus the conditional
variance of the $k$th increment of $M^{h,a}$ is
$$
 \E\!\left[
   \bigl(h^{1/4}m(Y_k^a,\beta^{(k)})\bigr)^2
   \,\middle|\,\mathcal F^B_{kh}\right]
 =\sqrt h\,q(Y_k^a),
$$
which proves the equality in \eqref{eq:qv}.

We use the discrete Brownian local-time law of large numbers:
for every bounded integrable kernel $v$,
\begin{equation}\label{eq:discrete-local-time-LLN}
 \sqrt h\sum_{k=0}^{\lfloor t/h\rfloor-1}
 v\!\left(\frac{B_{kh}-a}{\sqrt h}\right)
 \xrightarrow{\mathrm{ucp}}
 \left(\int_\R v(y)\,\mathrm dy\right)L_t^a(B).
\end{equation}
This is the local-time approximation used in \cite{Jacod1998}. For completeness, its extension from
regular compactly supported kernels to bounded $L^1$ kernels also follows from the estimate below. For $k\geq1$, the Gaussian density of $(B_{kh}-a)/\sqrt h$ is bounded by
$(2\pi k)^{-1/2}$. Hence, for $v\in L^1(\R)$,
\begin{equation}\label{eq:heat-bound}
 \sup_{a\in\R}
 \E\!\left[
   \sqrt h\sum_{k=1}^{\lfloor T/h\rfloor}
   \left|v\!\left(\frac{B_{kh}-a}{\sqrt h}\right)\right|
 \right]
 \leq C_T\|v\|_{L^1}.
\end{equation}
For bounded $v$, the $k=0$ contribution is at most $\sqrt h\|v\|_\infty$. Approximation in $L^1$ by regular compactly supported kernels, together with
\eqref{eq:heat-bound}, yields
\eqref{eq:discrete-local-time-LLN}; the corresponding limiting terms are controlled by the spatial continuity of Brownian local time. Applying \eqref{eq:discrete-local-time-LLN}
with $v=q$ proves \eqref{eq:qv}.

\noindent 
\emph{Step 4:}
For $d\in\R$, put
$c_d(y)=\E[m(y,\beta)m(y+d,\beta)].$
If $a\ne b$, then
$Y_k^b=Y_k^a+d_h$ with $d_h=(a-b)/\sqrt h$.
Consequently,
$$
 \langle M^{h,a},M^{h,b}\rangle_t
 =\sqrt h\sum_{k=0}^{\lfloor t/h\rfloor-1}
       c_{d_h}(Y_k^a).
$$
Cauchy--Schwarz gives
$$
 |c_d(y)|\leq \sqrt{q(y)q(y+d)},\qquad
 \|c_d\|_{L^1}
 \leq\int_\R\sqrt{q(y)}\sqrt{q(y+d)}\,\mathrm dy.
$$
As $\sqrt q\in L^2(\R)$, its $L^2$ inner product with a translate tends to zero as $|d|\to\infty$. To see this, first verify the claim for compactly supported functions, whose sufficiently distant translates have disjoint supports, and then approximate $\sqrt q$ in $L^2$.
Thus $\|c_{d_h}\|_{L^1}\to0$.
The functions $c_d$ are also uniformly bounded. Applying \eqref{eq:heat-bound} to $|c_{d_h}|$ yields
$$
 \E\!\left[
  \sup_{t\leq T}
  |\langle M^{h,a},M^{h,b}\rangle_t|
 \right]
 \leq \sqrt h\,\sup_d\|c_d\|_\infty
       +C_T\|c_{d_h}\|_{L^1}
 \longrightarrow0.
$$

Finally, the increment of $B^h$ over the $k$th grid cell
is $\sqrt h\,\beta_1^{(k)}$. Its conditional covariance with
the corresponding increment of $M^{h,a}$ is
$h^{3/4}r(Y_k^a)$. Therefore
$$
 \langle M^{h,a},B^h\rangle_t
 =h^{3/4}\sum_{k=0}^{\lfloor t/h\rfloor-1}r(Y_k^a),
$$
and \eqref{eq:heat-bound} and \eqref{eq:r-L1} imply
$$
 \E\!\left[
  \sup_{t\leq T}|\langle M^{h,a},B^h\rangle_t|
 \right]
 \leq h^{3/4}\|r\|_\infty
       +C_T h^{1/4}\|r\|_{L^1}
 \longrightarrow0.
$$
This completes the proof.
\end{proof}
Because $m$ is uniformly bounded, the conditional Lindeberg condition is automatic. The martingale stable central limit theorem (Jacod~\cite[Theorem~3-2]{Jacod1997}; see also
\cite[Chapter~IX, Theorem~7.28]{JacodShiryaev2003}), \eqref{eq:decomp}, and
Lemma~\ref{lem:brackets} imply jointly for every finite collection of distinct
levels $a_1,\ldots,a_d$ that
\begin{equation}\label{eq:brownjoint}
 \big(h^{-3/4}\{A^h(H(\cdot-a_j))-I(H(\cdot-a_j))\}\big)_{j=1}^d
 \st \big(\sqrt c_*\,V^{a_j}_{L_\cdot^{a_j}(B)}\big)_{j=1}^d.
\end{equation}

The stability in \eqref{eq:brownjoint} is relative to the completed natural filtration of $B$. Indeed, in this filtration every bounded martingale $N$ has a representation
$N_t=N_0+\int_0^t H_s\,\dd B_s$. If $N$ is orthogonal to $B$, then $\langle N,B\rangle_t=\int_0^t H_s\,\dd s=0$ for all $t$, so $N=N_0$. Thus the additional orthogonality condition against
martingales orthogonal to the driving Brownian motion in the discrete stable martingale theorem is automatic.

\subsection{On the exact value of the constant $c_*$}
\begin{lemma}
    $$  c_*=\int_{\R}\E[m(y,\beta)^2]\,\dd y = -\sqrt{\frac2\pi}\,
    \zeta\!\left(-\frac12\right).$$
\end{lemma}

\begin{proof}

Let $\beta$ be a Brownian motion starting from zero, and define
$$
 F_k(y)
 :=H(y+\beta_k)-\int_0^1H(y+\beta_{k+u})\,\dd u,
 \qquad k\ge0.
$$
Thus $F_k(y)$ is the Riemann error on the cell $[k,k+1]$ for a path whose position at time zero is $y$. Set
$$
 C_0=\int_{\R}\E[F_0(y)^2]\,\dd y,
 \qquad
 C_k=\int_{\R}\E[F_0(y)F_k(y)]\,\dd y,
 \quad k\ge1.
$$
The spatial Lebesgue measure is invariant under Brownian translations: whenever the integrals are well defined,
$$
 \int_{\R}\E[\varphi(y+\beta_k)]\,\dd y
 =\int_{\R}\varphi(z)\,\dd z.
$$
Together with the stationary increments of Brownian motion, this
implies that, for $0\le i<j$,
$$
 \int_{\R}\E[F_i(y)F_j(y)]\,\dd y=C_{j-i}.
$$
Here invariance refers to integration over the initial position $y$; it does not assert the existence of a stationary probability distribution for Brownian motion.

We first establish an elementary identity for the step function $H=\mathbf 1_{[0,\infty)}$. Put
$D_a(y)=H(y+a)-H(y)$. The function $D_a$ is supported on an
interval of length $|a|$ and takes values in $\{-1,0,1\}$.
Consequently,
$$
 \int_{\R}D_a(y)^2\,\dd y=|a|.
$$
Applying the polarization identity to $D_a$ and $D_c$ gives
$$
 \int_{\R}D_a(y)D_c(y)\,\dd y
 =\frac{|a|+|c|-|a-c|}{2}.
$$
Since
$H(y+a)-H(y+b)=D_a(y)-D_b(y)$, expansion of the product yields
\begin{equation}\label{eq:step-id}
 \int_{\R}
 \{H(y+a)-H(y+b)\}
 \{H(y+c)-H(y+d)\}\,\dd y
 =
 \frac{|a-d|+|b-c|-|a-c|-|b-d|}{2}.
\end{equation}
Because
$$
 F_0(y)=\int_0^1\{H(y)-H(y+\beta_u)\}\,\dd u,
$$
identity \eqref{eq:step-id}, with
$(a,b,c,d)=(0,\beta_u,0,\beta_v)$, shows that
$$ C_0
 =\frac12\int_0^1\!\int_0^1
 \E\bigl[|\beta_u|+|\beta_v|-|\beta_u-\beta_v|\bigr]
 \,\dd u\,\dd v
 =\frac25\sqrt{\frac2\pi}.$$

For $k\ge1$, apply \eqref{eq:step-id} to the two factors
$H(y)-H(y+\beta_u)$ and
$H(y+\beta_k)-H(y+\beta_{k+v})$. This gives
$$
\begin{aligned}
 C_k
 =\frac12\int_0^1\!\int_0^1
 \E\bigl[
 |\beta_{k+v}|+|\beta_k-\beta_u|-|\beta_k|-|\beta_{k+v}-\beta_u|
 \bigr]\,\dd u\,\dd v.
\end{aligned}
$$
Since $0\le u,v\le1$ and $k\ge1$, the four Brownian
increments appearing here have variances
$k+v$, $k-u$, $k$, and $k+v-u$, respectively. Thus
\begin{align}
 C_k&=\frac12\sqrt{\frac2\pi}\,s_k,
 \label{eq:ck}
 \end{align}
 and 
\begin{align} \label{eq:sk-explicit}
 s_k&=
 \int_0^1\!\int_0^1
 \bigl\{
 \sqrt{k+v}+\sqrt{k-u}
 -\sqrt{k}-\sqrt{k+v-u}
 \bigr\}\,\dd u\,\dd v \notag  \\ 
&= \frac23\bigl\{(k+1)^{3/2}-(k-1)^{3/2}\bigr\}
 -\sqrt{k} -\frac4{15}\bigl\{
 (k+1)^{5/2}-2k^{5/2}+(k-1)^{5/2}
 \bigr\}.
\end{align}
The covariance series is absolutely convergent. Indeed, if
$\xi (x)=\sqrt{x}$, then the integrand defining $s_k$ equals
$$
 \xi (k+v)-\xi (k+v-u)-\xi(k)+\xi(k-u)
 =
 \int_0^u\!\int_0^v \xi''(k-u'+v')\,\dd v'\,\dd u'.
$$
As $\xi''(x)=-\tfrac14x^{-3/2}$, this expression is nonpositive. For $k\ge2$ its absolute value is bounded by
$Cuv(k-1)^{-3/2}$, whence
$$
 |s_k|\le C(k-1)^{-3/2},
 \qquad k\ge2.
$$
In particular, $\sum_{k\ge1}|C_k|<\infty$. A Taylor expansion gives the more precise asymptotic relation
$$
 s_k=-\frac1{16}k^{-3/2}+O(k^{-5/2}).
$$
The Poisson equation $(P_1-I)U=g$ and the definition of $m$ imply the pathwise identity
$$
	F_k(y)
	=
	m(y+\beta_k,\Delta\beta^{(k)})
	+U(y+\beta_{k+1})-U(y+\beta_k),
	$$
	where
	$\Delta\beta^{(k)}_u=\beta_{k+u}-\beta_k$, $0\le u\le1$.
	Consequently,
	\begin{equation}\label{eq:whole-error-decomposition}
	\sum_{k=0}^{N-1}F_k(y)
	=
	\sum_{k=0}^{N-1}m(y+\beta_k,\Delta\beta^{(k)})
	+U(y+\beta_N)-U(y).
	\end{equation}
The summands in the first term on the right are martingale differences. Their mixed expectations at distinct times vanish. Spatial translation invariance then yields
	\begin{equation}\label{eq:martingale-integrated-square}
	\int_{\R}
	\E\left[
	\left(
	\sum_{k=0}^{N-1}m(y+\beta_k,\Delta\beta^{(k)})
	\right)^2
	\right]\dd y
	=
	N\int_{\R}\E[m(y,\beta)^2]\,\dd y
	=Nc_*.
	\end{equation}
It remains to check that the last term in \eqref{eq:whole-error-decomposition} does not contribute
after division by $N$. Since $U$ is bounded and has finite total variation, its translation inequality gives
$$
 \int_{\R}
 |U(y+z)-U(y)|\,\dd y
 \le \operatorname{TV}(U)|z|.
$$
Using
$|U(y+z)-U(y)|^2
 \le2\|U\|_\infty|U(y+z)-U(y)|$, we obtain
\begin{equation}\label{eq:boundary-integrated-square}
\begin{aligned}
 \int_{\R}\E\big[|U(y+\beta_N)-U(y)|^2\big]\,\dd y
 &\le
 2\|U\|_\infty\operatorname{TV}(U)\E[|\beta_N|]=O(\sqrt N).
\end{aligned}
\end{equation}
By Cauchy--Schwarz, the spatially integrated cross term between the martingale sum and this boundary term is
$O(N^{3/4})=o(N)$, in view of
\eqref{eq:martingale-integrated-square} and
\eqref{eq:boundary-integrated-square}. Squaring
\eqref{eq:whole-error-decomposition}, integrating, and
dividing by $N$ therefore proves
\begin{equation*}
 c_*=
 \lim_{N\to\infty}\frac1N
 \int_{\R}
 \E\left[
  \left(\sum_{k=0}^{N-1}F_k(y)\right)^2
 \right]\dd y.
\end{equation*}

On the other hand, spatial translation invariance and the definitions of $C_k$ give the exact finite-$N$ identity
$$
 \int_{\R}
 \E\left[
  \left(\sum_{k=0}^{N-1}F_k(y)\right)^2
 \right]\dd y
 =
 NC_0+2\sum_{k=1}^{N-1}(N-k)C_k.
$$
Because $\sum_{k\ge1}|C_k|<\infty$, division by $N$ followed by dominated convergence yields the
Green--Kubo identity
\begin{equation}\label{eq:cGreenKubo}
 c_*=\int_{\R}\E[m(y,\beta)^2]\,\dd y
  =C_0+2\sum_{k=1}^{\infty}C_k.
\end{equation}
Thus the martingale variance agrees with the sum of all same-cell and cross-cell covariances of the original, uncorrected error.

Summing \eqref{eq:sk-explicit} from $k=1$ to $N$ and
telescoping the finite differences gives
\begin{align*}
 \sum_{k=1}^N s_k
 =
 \frac23\bigl\{(N+1)^{3/2}+N^{3/2}-1\bigr\}
 -\sum_{k=1}^N\sqrt{k}-\frac4{15}\bigl\{
 (N+1)^{5/2}-N^{5/2}-1
 \bigr\}.
\end{align*}
Euler--Maclaurin summation gives
$$
 \sum_{k=1}^N\sqrt{k}
 =
 \frac23N^{3/2}
 +\frac12\sqrt N
 +\zeta\!\left(-\frac12\right)
 +o(1).
$$
Expanding the remaining powers of $N+1$, we see that the terms of orders $N^{3/2}$ and $\sqrt N$ cancel. The constant term is
$$
 \sum_{k=1}^{\infty}s_k
 =-\frac25-\zeta\!\left(-\frac12\right).
$$
Finally,  \eqref{eq:ck}, and
\eqref{eq:cGreenKubo} imply
\begin{equation*}
\begin{aligned}
 c_*=\sqrt{\frac2\pi}
   \left\{\frac25+\sum_{k=1}^{\infty}s_k\right\}=-\sqrt{\frac2\pi}\,
    \zeta\!\left(-\frac12\right).
\end{aligned}
\end{equation*}
In particular, $c_*>0$ because $\zeta(-1/2)<0$.
\end{proof}

\subsection{From finitely many steps to arbitrary bounded variation}
Recall that $m$ is uniformly bounded, and that
$q(y)=\E[m(y,\beta)^2]$ is bounded and integrable. 
Recall also that
$Z_t^{h,a}=h^{-3/4}\{A_t^h(H(\cdot-a))-I_t(H(\cdot-a))\} =M_t^{h,a}+R_t^{h,a}$, where
$ M_t^{h,a}
=h^{1/4}\sum_{k=0}^{\lfloor t/h\rfloor-1}
m\!\left(Y_k^a,\beta^{(k)}\right)$, and 
$\sup_{a\in\R}\sup_{t\le T}|R_t^{h,a}|
 \le C h^{1/4}$.

\begin{lemma}
\label{lem:atomless}
For every $p\ge2$ and $T<\infty$,
\begin{equation}\label{eq:uniform}
 \sup_{0<h\le1}\sup_{a\in\R}
 \E\left[\sup_{t\le T}|Z_t^{h,a}|^{2p}\right]
 <\infty.
\end{equation}
If $\nu$ is a finite signed measure without atoms, then
\begin{equation*}
 \int_\R Z_{\cdot}^{h,a}\,\nu(\mathrm da)
 \xrightarrow{\mathrm{ucp}}0.
\end{equation*}
If $\nu$ is purely atomic, its atom sum can be approximated in $L^2(\Omega;C([0,T]))$, uniformly in $h$, by retaining finitely
many atoms.
\end{lemma}

\begin{proof}
Write $Y_k^a=(B_{kh}-a)/\sqrt h$. All constants below may depend on $p$ and $T$, but not on $h$ or $a$.

\emph{Step 1: a conditional heat-kernel estimate.}
Consider $N$ consecutive grid indices, starting at an arbitrary index $j$, and set
$$
 A_{j,N}^a
   =\sqrt h\sum_{k=j}^{j+N-1}q(Y_k^a).
$$
Conditionally on $\mathcal F^B_{jh}$, the first summand is bounded by $\sqrt h\|q\|_\infty$. For $\ell\ge1$, the Brownian transition density gives
$$
 \E[q(Y_{j+\ell}^a)\mid\mathcal F^B_{jh}]
 \le
 \min\left\{\|q\|_\infty,\,
           \frac{\|q\|_{L^1}}{\sqrt{2\pi\ell}}\right\}.
$$
Consequently, uniformly in the starting index, level, and
Brownian position at time $jh$,
\begin{equation}\label{eq:conditional-bracket-first}
 \E[A_{j,N}^a\mid\mathcal F^B_{jh}]
 \le C\sqrt h\left(1+\sum_{\ell=1}^{N-1}\ell^{-1/2}\right)
 \le C\sqrt{Nh+h}.
\end{equation}
The same estimate holds when the sum starts at any later grid index and ends no later than $j+N-1$.

Since the summands of $A_{j,N}^a$ are nonnegative, the ordered-index expansion of $(A_{j,N}^a)^p$, followed by successive conditioning and
\eqref{eq:conditional-bracket-first}, yields
\begin{equation}\label{eq:bracket-moments}
 \sup_{a,j}\E[(A_{j,N}^a)^p]
 \le C_p(Nh+h)^{p/2}.
\end{equation}
Indeed, we first prove \eqref{eq:bracket-moments} for an integer $m\ge2$.
Since $q\ge0$, the multinomial expansion, with the indices in each product rearranged in nondecreasing order, gives
$$
 (A_{j,N}^a)^m
 \le m!
 \sum_{j\le k_1\le\cdots\le k_m<j+N}
       \prod_{\ell=1}^{m}
          \bigl(\sqrt h\,q(Y_{k_\ell}^a)\bigr).
$$
The factor $m!$ is an upper bound for the multiplicity of each ordered product; the inequality also includes products with repeated indices.

Consider the expectation of the sum on the right. For fixed $k_1\le\cdots\le k_{m-1}$, the product of its first $m-1$ factors is $\mathcal F_{k_{m-1}h}$-measurable. The conditional
first-moment estimate \eqref{eq:conditional-bracket-first}, applied to the remaining grid interval, yields
$$
 \E\!\left[
    \sum_{k_m=k_{m-1}}^{j+N-1}
       \sqrt h\,q(Y_{k_m}^a)
       \,\middle|\,\mathcal F_{k_{m-1}h}
     \right]
 \le C\sqrt{Nh+h}.
$$
The lower summation limit is $k_{m-1}$, so this bound also covers the case $k_m=k_{m-1}$. Therefore
\begin{align*}
 &\E\!\left[
   \sum_{j\le k_1\le\cdots\le k_m<j+N}
       \prod_{\ell=1}^{m}
          \bigl(\sqrt h\,q(Y_{k_\ell}^a)\bigr)
       \right] 
       \le
 C\sqrt{Nh+h}\,
 \E\!\left[
   \sum_{j\le k_1\le\cdots\le k_{m-1}<j+N}
       \prod_{\ell=1}^{m-1}
          \bigl(\sqrt h\,q(Y_{k_\ell}^a)\bigr)
       \right].
\end{align*}
Repeating this conditioning argument for $k_{m-1},k_{m-2},\ldots,k_2$, and finally applying
\eqref{eq:conditional-bracket-first} to the sum over $k_1$, gives
$$
 \sup_{a,j}\E[(A_{j,N}^a)^m]
 \le m!C^m(Nh+h)^{m/2}.
$$

For an arbitrary real $p\ge2$, choose the integer $m=\lceil p\rceil$. By Lyapunov's inequality,
$$
 \E[(A_{j,N}^a)^p]
 \le \bigl(\E[(A_{j,N}^a)^m]\bigr)^{p/m}
 \le (m!)^{p/m}C^p(Nh+h)^{p/2}.
$$
This proves \eqref{eq:bracket-moments} for every $p\ge2$, uniformly in $a$ and $j$.

\emph{Step 2: moment bounds for the martingale.} The increments
$$
 D_k^{h,a}=h^{1/4}m(Y_k^a,\beta^{(k)})
$$
are centered conditionally on $\mathcal F^B_{kh}$, and
$$
 \E[(D_k^{h,a})^2\mid\mathcal F^B_{kh}]
 =\sqrt h\,q(Y_k^a).
$$
Thus $A_{j,N}^a$ is the predictable quadratic variation of the martingale over these $N$ cells. The discrete martingale moment inequality gives
\begin{align}
 \E\left[
 \max_{j\le n\le j+N}
 \left|\sum_{k=j}^{n-1}D_k^{h,a}\right|^{2p}
 \right]
 &\le C_p\E[(A_{j,N}^a)^p]
       +C_p\sum_{k=j}^{j+N-1}\E[|D_k^{h,a}|^{2p}].
 \label{eq:martingale-moment}
\end{align}
The second term is controlled by the boundedness of $m$:
$|m|^{2p}\le\|m\|_\infty^{2p-2}|m|^2$. Hence
$$
 \sum_{k=j}^{j+N-1}\E[|D_k^{h,a}|^{2p}]
 \le C h^{p/2}\sum_{k=j}^{j+N-1}\E[q(Y_k^a)]
 \le C h^{(p-1)/2}\E[A_{j,N}^a]
 \le C(Nh+h)^{p/2},
$$
where the last inequality follows from \eqref{eq:conditional-bracket-first}. Combining this bound
with \eqref{eq:bracket-moments} and \eqref{eq:martingale-moment} gives
\begin{equation*}
 \sup_{a,j}
 \E\left[
 \max_{j\le n\le j+N}
 \left|\sum_{k=j}^{n-1}D_k^{h,a}\right|^{2p}
 \right]
 \le C_p(Nh+h)^{p/2}.
\end{equation*}
Taking $j=0$ and $N=\lfloor T/h\rfloor$ proves the uniform $2p$-moment bound for $\sup_{t\le T}|M_t^{h,a}|$. The bound $\sup_{a,t}|R_t^{h,a}|\le Ch^{1/4}$ then proves
\eqref{eq:uniform}.

\emph{Step 3: tightness after integration against a finite measure.}
Let $\nu$ be any finite signed measure and put $V=|\nu|(\R)$. Define the integrated martingale increments
$$
 D_k^{h,\nu}
 =\int_\R D_k^{h,a}\,\nu(\mathrm da).
$$
They are conditionally centered. By Cauchy--Schwarz with respect to $|\nu|$,
$$
 \E[(D_k^{h,\nu})^2\mid\mathcal F^B_{kh}]
 \le V\sqrt h\int_\R q(Y_k^a)\,|\nu|(\mathrm da),
 \qquad
 |D_k^{h,\nu}|\le C Vh^{1/4}.
$$
Jensen's inequality with respect to the probability measure $|\nu|/V$, followed by \eqref{eq:bracket-moments}, shows that the $p$th moment of the bracket of
$\sum D_k^{h,\nu}$ over $N$ cells is bounded by
$$
 C_pV^{2p}(Nh+h)^{p/2}.
$$
The argument of Step 2 therefore yields
\begin{equation}\label{eq:integrated-increments}
 \E\left[\left|
 \sum_{k=j}^{j+N-1}D_k^{h,\nu}
 \right|^{2p}\right]
 \le C_pV^{2p}(Nh+h)^{p/2}.
\end{equation}

Let $S_t^{h,\nu}=\int_\R Z_t^{h,a}\,\nu(\mathrm da)$. For $p>2$, estimate \eqref{eq:integrated-increments} implies tightness of the linearly interpolated grid martingales:
their $2p$-moment increment bound has time exponent $p/2>1$. The interpolation error is at most $CVh^{1/4}$, because each martingale increment is bounded by $CVh^{1/4}$.
Also,
$$ \sup_{t\le T}
 \left|\int_\R R_t^{h,a}\,\nu(\mathrm da)\right|
 \le CVh^{1/4}.
$$
It follows that the family $(S^{h,\nu})_{h>0}$ is $C$-tight.

\emph{Step 4: an atomless measure.}
Fix $t\le T$. For $a\ne b$, the joint convergence of $(Z^{h,a},Z^{h,b})$ in \eqref{eq:brownjoint} has limiting components with zero covariance. The uniform fourth-moment bound from
\eqref{eq:uniform} makes $\{Z_t^{h,a}Z_t^{h,b}: h>0\}$ uniformly integrable.
Therefore
\begin{equation}\label{eq:off-diagonal-covariance}
 \E[Z_t^{h,a}Z_t^{h,b}]\longrightarrow0,
 \qquad a\ne b.
\end{equation}
Moreover, Cauchy--Schwarz and \eqref{eq:uniform} give
$$
 \sup_{a,b,h}
 |\E[Z_t^{h,a}Z_t^{h,b}]|<\infty.
$$
If $\nu$ has no atoms, then $(|\nu|\otimes|\nu|)(\{(a,a):a\in\R\})=0$.
For each $t$, the map $(a,\omega)\mapsto Z_t^{h,a}(\omega)$ is
jointly measurable: $(x,a)\mapsto\ind_{\{x\ge a\}}$ is Borel
measurable, and Brownian paths are continuous. The uniform moment
estimate \eqref{eq:uniform} and $|\nu|(\R)<\infty$ justify Fubini
for the products below. Fubini's theorem, dominated convergence, and
\eqref{eq:off-diagonal-covariance} thus yield
$$
 \E\big[|S_t^{h,\nu}|^2\big]
 =\iint_{\R^2}
   \E[Z_t^{h,a}Z_t^{h,b}]\,\nu(\mathrm da)\nu(\mathrm db)
 \longrightarrow0.
$$
We have proved convergence to zero at each fixed time. Together with the $C$-tightness established in Step 3, this implies $S^{h,\nu}\xrightarrow{\mathrm{ucp}}0$.

\emph{Step 5: the tail of an atomic measure.} Write a purely atomic finite signed measure as
$\nu=\sum_{j\ge1}w_j\delta_{a_j}$, where $\sum_j|w_j|<\infty$. By Minkowski's inequality and
\eqref{eq:uniform},
$$ \sup_{0<h\le1} \left(
 \E\left[\sup_{t\le T}
 \left|\sum_{j>J}w_jZ_t^{h,a_j}\right|^2\right]
 \right)^{1/2}
 \le
 \sum_{j>J}|w_j|
 \sup_{h,a}
 \left(\E\big[\sup_{t\le T}|Z_t^{h,a}|^2\big]\right)^{1/2}
 \le C_T\sum_{j>J}|w_j|.
$$
The right-hand side tends to zero as $J\to\infty$, uniformly in $h$. Since each $Z^{h,a_j}$ has continuous paths, this is the asserted approximation in $L^2(\Omega;C([0,T]))$.
\end{proof}

We now prove Theorem~\ref{thm:main} when $X=B$. Let $\mu=\mathrm df$ denote the finite signed Stieltjes measure associated with a right-continuous representative of $f$. Then
\begin{equation}\label{eq:BV-Stieltjes-proof}
 f(x)=f(-\infty)+\int_{\R}H(x-a)\,\mu(\mathrm da).
\end{equation}
For $t\in[0,T]$, write
$$
 A_t^h(f)
 =h\sum_{k=0}^{\lfloor t/h\rfloor-1}f(B_{kh})
  +(t-h\lfloor t/h\rfloor)f(B_{h\lfloor t/h\rfloor}),
 \qquad
 I_t(f)=\int_0^t f(B_s)\,\mathrm ds,
$$
and recall that
$$
 Z_t^{h,a}
 =h^{-3/4}
 \bigl\{A_t^h(H(\cdot-a))-I_t(H(\cdot-a))\bigr\}.
$$
The approximation of the constant $f(-\infty)$ is exact.
Since $|\mu|(\R)<\infty$ and the integrands are bounded for each fixed $h$, \rev{joint measurability of $(a,\omega)\mapsto H(B_t(\omega)-a)$ and} \eqref{eq:BV-Stieltjes-proof} and Fubini's
theorem give, simultaneously for $t\in[0,T]$, 
\begin{equation}\label{eq:BV-error-representation}
 E_t^h(f)
 :=h^{-3/4}\{A_t^h(f)-I_t(f)\}
 =\int_{\R} Z_t^{h,a}\,\mu(\mathrm da).
\end{equation}

Decompose $\mu$ into its atomic and atomless parts:
$$ \mu=\mu_{\mathrm{at}}+\mu_{\mathrm{diff}},
 \qquad
 \mu_{\mathrm{at}}
   =\sum_{j=1}^{\infty}w_j\delta_{a_j},
 \qquad
 \sum_{j=1}^{\infty}|w_j|<\infty.
$$
Here the $a_j$ are distinct and $\mu_{\mathrm{diff}}$ is a finite signed measure without atoms. Equation \eqref{eq:BV-error-representation} becomes
\begin{equation*}
 E^h(f)
 =\sum_{j=1}^{\infty}w_jZ^{h,a_j}
  +\int_{\R}Z^{h,a}\,\mu_{\mathrm{diff}}(\mathrm da).
\end{equation*}
Lemma~\ref{lem:atomless} applies to the second term and yields
\begin{equation}\label{eq:BV-diffuse-vanishes}
 \int_{\R}Z_{\cdot}^{h,a}\,\mu_{\mathrm{diff}}(\mathrm da)
 \xrightarrow{\mathrm{ucp}}0.
\end{equation}

Fix $J\ge1$ and set 
$$E^{h,J}
   =\sum_{j=1}^{J}w_jZ^{h,a_j}. $$
The joint stable convergence in \eqref{eq:brownjoint} and the
continuous mapping theorem give
\begin{equation}\label{eq:BV-finite-atoms}
 E^{h,J}
 \xrightarrow{\mathrm{st}}
 G^J,
 \qquad
 G_t^J=\sqrt c_*\sum_{j=1}^{J}
             w_j\textcolor{black}{V^{a_j}}_{L_t^{a_j}(B)},
\end{equation}
where the Brownian motions $\textcolor{black}{V^{a_j}}$ are mutually independent and independent of the original Brownian path $B$ on an extension of the probability space.

The number $J$ can now tend to infinity. Indeed, the atomic tail estimate of Lemma~\ref{lem:atomless} gives
\begin{equation}\label{eq:BV-prelimit-tail}
 \sup_{0<h\le1}
 \left(
 \E\left[\sup_{t\le T}
 \left|
   \sum_{j>J}w_jZ_t^{h,a_j}
 \right|^2\right]
 \right)^{1/2}
 \le C_T\sum_{j>J}|w_j|
 \longrightarrow0.
\end{equation}
The limiting series also converges in $L^2(\widetilde\Omega;C([0,T]))$. To see this, the
Burkholder--Davis--Gundy inequality and the uniform bound $\sup_a\E L_T^a(B)<\infty$ imply
$$
 \sup_a
 \left(
 \widetilde{\E}\Big[
 \sup_{t\le T}|\textcolor{black}{V^{a_j}}_{L_t^a(B)}|^2\Big]
 \right)^{1/2}
 \le C_T.
$$
Minkowski's inequality therefore yields
$$
 \left(
 \widetilde{\E}\left[
 \sup_{t\le T}
 \left|
  \sqrt c_*\sum_{j>J}
      w_j\textcolor{black}{V^{a_j}}_{L_t^{a_j}(B)}
 \right|^2\right]
 \right)^{1/2}
 \le C_T\sum_{j>J}|w_j|
 \longrightarrow0.
$$
Thus
$$
 G_t:=\sqrt c_*\sum_{j=1}^{\infty}
             w_j\textcolor{black}{V^{a_j}}_{L_t^{a_j}(B)}
$$
is well defined as a continuous process.

Finally, combine the finite-dimensional stable convergence \eqref{eq:BV-finite-atoms} with the prelimit tail estimate \eqref{eq:BV-prelimit-tail}, the convergence $G^J\to G$,
and \eqref{eq:BV-diffuse-vanishes}. The converging-together argument, applied also after multiplication by any bounded $\mathcal F_T^B$-measurable random variable, proves
$$
 E^h(f)\xrightarrow{\mathrm{st}}G.
$$
This proves Theorem~\ref{thm:main} for $X=B$.

\subsection{Reduction of the diffusion to Brownian motion}
Define
$ S(x)=\int_{x_0}^x\frac{\mathrm du}{\sigma(u)}$, and $ Y_t=S(X_t)$.
Since $\sigma>0$, the map $S$ is strictly increasing, onto $\R$, and  has an inverse $S^{-1}:\R\to\R$. It\^o's formula gives
\begin{equation}\label{eq:lamperti-SDE}
 \mathrm dY_t=\alpha(Y_t)\,\mathrm dt+\mathrm dW_t,
 \qquad
 \alpha(y)
 =
 \frac{b(S^{-1}(y))}{\sigma(S^{-1}(y))}
 -\frac12\sigma'(S^{-1}(y)).
\end{equation}
The function $\alpha$ is bounded on compact intervals.
Moreover, if $f_S=f\circ S^{-1}$, then $f_S$ has finite total
variation and
\begin{equation}\label{eq:variation-and-jumps}
 \operatorname{TV}(f_S)=\operatorname{TV}(f),
 \qquad
 \Delta f_S(S(a))=\Delta f(a).
\end{equation}
The first equality follows because the increasing bijection $S^{-1}$ maps partitions of $\R$ to partitions of $\R$; the second follows by taking the left and right limits at
$S(a)$. Pathwise,
\begin{equation} \label{eq:transformed-error}
 \int_0^t f(X_s)\,\mathrm ds=\int_0^t f_S(Y_s)\,\mathrm ds,
 \qquad
 A_t^h(f;X)=A_t^h(f_S;Y).
\end{equation}

Fix $R>|Y_0|$ and set
$$
 \tau_R=\inf\{t\ge0:|Y_t|\ge R\}.
$$
On $[0,\tau_R]$, the drift $\alpha(Y_t)$ is bounded by a constant depending on $R$. To obtain a process defined as Brownian motion on the whole interval $[0,T]$ after the
change of measure, define
$$
 \overline Y_t^{\,R}
 =Y_{t\wedge\tau_R}
   +W_t-W_{t\wedge\tau_R}.
$$
With $\theta_t^R=\alpha(Y_t)\mathbf 1_{\{t<\tau_R\}}$,
equation \eqref{eq:lamperti-SDE} implies
$$
 \overline Y_t^{\,R}
 =Y_0+\int_0^t\theta_s^R\,\mathrm ds+W_t.
$$
The predictable process $\theta^R$ is bounded on $[0,T]$.
Consequently, Novikov's condition holds and
$$
 D_T^R
 =\exp\left(
   -\int_0^T\theta_s^R\,\mathrm dW_s
   -\frac12\int_0^T|\theta_s^R|^2\,\mathrm ds
 \right)
$$
defines an equivalent probability measure
$\mathrm d\mathbb Q_R=D_T^R\,\mathrm d\mathbb P$ on $\mathcal F_T$.
By Girsanov's theorem,
$$
 W_t^R=W_t+\int_0^t\theta_s^R\,\mathrm ds
$$
is a Brownian motion under $\mathbb Q_R$, and therefore
\begin{equation}\label{eq:extended-Brownian}
 \overline Y_t^{\,R}=Y_0+W_t^R,
 \qquad 0\le t\le T.
\end{equation}
On the event $A_R=\{\tau_R>T\}$, we have $\overline Y^{\,R}=Y$ throughout $[0,T]$. Hence the
occupation integrals and the Riemann errors computed from these two paths agree on $A_R$. Under $\mathbb Q_R$, \eqref{eq:extended-Brownian} allows us to apply the Brownian
stable CLT to the BV function $f_S$.

\begin{lemma}
	\label{lem:reduction-filtrations}
	For every $R\ge1$ and $0\le t\le T$,
	\begin{equation}\label{eq:filtration-equality}
		\mathcal F_t^W=\mathcal F_t^{W^R},
	\end{equation}
	up to the common completion. In particular, both
	$A_R$ and $D_R$ are $\mathcal F_T^{W^R}$-measurable.
\end{lemma}

\begin{proof}
The paths $Y$ and $\overline Y^{\,R}$ agree until the first exit of $Y$ from $(-R,R)$, including the exit time. Since both start at $Y_0=0$, their first exit times agree:
	$$	\overline\tau_R=\tau_R.$$
Equation \eqref{eq:extended-Brownian} shows that
	$\overline Y^{\,R}=Y_0+W^R$ under $\mathbb Q_R$. In particular, $\overline\tau_R$ can be determined from the path of $W^R$. We may therefore rewrite the stopped drift as
	$$
	\theta_s^R
	=\alpha(Y_0+W_s^R)
	\ind_{\{s<\overline\tau_R\}}.
	$$
	Rearranging the definition of $W^R$ yields
	$$
	W_t=W_t^R-
	\int_0^t
	\alpha(Y_0+W_s^R)
	\ind_{\{s<\overline\tau_R\}}\,\mathrm ds.
	$$
	Thus $W$ up to time $t$ can be recovered from $W^R$ up to time $t$, and	$\mathcal F_t^W\subseteq\mathcal F_t^{W^R}$.
	
For the reverse inclusion, $X$ is a strong solution with deterministic initial point. Hence $Y$, $\tau_R$, and $\theta^R$ are adapted to the filtration of $W$.
	The formula
	$$
	W_t^R=W_t+\int_0^t\theta_s^R\,\mathrm ds
	$$
	then shows that
	$\mathcal F_t^{W^R}\subseteq\mathcal F_t^W$.
Because $\mathbb P$ and $\mathbb Q_R$ are equivalent, their null sets on $\mathcal F_T$ agree, so the filtration equality remains valid after completion.
	
	The event $A_R=\{\overline\tau_R>T\}$ is measurable
	with respect to $\mathcal F_T^{W^R}$. Also,
	$D_R=(D_T^R)^{-1}$ is
	$\mathcal F_T^W$-measurable and therefore
	$\mathcal F_T^{W^R}$-measurable.
\end{proof}

We next place the limiting processes for all localization levels $R$ on a single auxiliary probability space. This is needed for the final localization argument: on $\{\tau_R>T\}$ we shall compare the limit associated with $\overline Y^{\,R}$ and the limit associated with $Y$ pathwise, using the same auxiliary Brownian motions.

Since $f\in\BV(\R)$, its set $J_f$ of nonzero jump points is at most countable. Let
$$
 \widetilde\Omega
   =\Omega\times\prod_{a\in J_f}C([0,\infty),\R),
$$
and let $V^a$ be the coordinate process in the factor indexed by $a$. Give each such factor standard Wiener measure. We use the same coordinate processes $(V^a)_{a\in J_f}$ for every $R$; the jump levels of $f_S=f\circ S^{-1}$ are $S(a)$, $a\in J_f$, so this amounts only to relabeling the auxiliary Brownian motions in the Brownian stable CLT.

On this common space, define
$$
 \widetilde{\mathbb P}
   =\mathbb P\otimes
       \bigotimes_{a\in J_f}\mathcal L(V^a),
 \qquad
 \widetilde{\mathbb Q}_R
   =\mathbb Q_R\otimes
       \bigotimes_{a\in J_f}\mathcal L(V^a).
$$
Thus $\widetilde{\mathbb P}$ does not depend on $R$, whereas only the original-path marginal of $\widetilde{\mathbb Q}_R$ changes with $R$. Under either measure, the processes $(V^a)_{a\in J_f}$ are mutually independent standard Brownian motions and are independent of the original Brownian sigma-field. In view of \eqref{eq:filtration-equality}, under $\widetilde{\mathbb Q}_R$
they are also independent of the Brownian path $\overline Y^{\,R}=Y_0+W^R$.

The two normalized errors used below are
$$E_h
	=h^{-3/4}
	\{A^h_\cdot(f_S;Y)-I_\cdot(f_S;Y)\}, \quad 
	E_h^R
	=h^{-3/4}
	\{A^h_\cdot(f_S;\overline Y^{\,R})
	-I_\cdot(f_S;\overline Y^{\,R})\}.$$
Define the proposed limiting processes on this common extension by
$$
	G_t
	=\sqrt{c_*}\sum_{a\in J_f}\Delta f(a)\,
	V^a_{L_t^{S(a)}(Y)},\quad 
	G_t^R
	=\sqrt{c_*}\sum_{a\in J_f}\Delta f(a)\,
	V^a_{L_t^{S(a)}(\overline Y^{\,R})},
$$
where their convergence as series of continuous processes is verified below. 

\begin{lemma}
	\label{lem:reduction-common-extension}
	For every $R\ge1$,
	$$
	\frac{\mathrm d\widetilde{\mathbb P}}
	{\mathrm d\widetilde{\mathbb Q}_R}
	(\omega,\mathbf v)=D_R(\omega).
	$$
The series defining $G$ and $G^R$ converge inconditional $L^2$ with the supremum norm on $C([0,T])$ and admit continuous versions. Moreover, on $A_R$,
	\begin{equation}\label{eq:localization-identities}
		E_h=E_h^R,\qquad G=G^R
		\quad\text{on }[0,T].
	\end{equation}
\end{lemma}

\begin{proof}
	We first check the density formula. Let $\kappa =  \bigotimes_{a\in J_f}\mathcal L(V^a).$
 For any
	nonnegative measurable function $\Psi$ on
	$\widetilde\Omega$, Fubini's theorem and
	$\mathrm d\mathbb P=D_R\,\mathrm d\mathbb Q_R$
	give
	\begin{align*}
		\widetilde{\E}_{\mathbb P}[\Psi]
		&=\int_\Omega
		\left(\int\Psi(\omega,\mathbf v)\,
		\kappa(\mathrm d\mathbf v)\right)
		\mathbb P(\mathrm d\omega)=\int_\Omega D_R(\omega)
		\left(\int\Psi(\omega,\mathbf v)\,
		\kappa(\mathrm d\mathbf v)\right)
		\mathbb Q_R(\mathrm d\omega)=\widetilde{\E}_{\mathbb Q_R}[D_R\Psi].
	\end{align*}
This proves the asserted Radon--Nikodym formula.	Since the auxiliary marginal is always $\nu$, the	processes $(V^a)_{a\in J_f}$ are independent Brownian motions, independent of the original path, under both product measures.
	
We next justify the two infinite series. Conditionalon an original path $z$ with a continuous spatial
local-time profile, each time change $t\mapsto L_t^{S(a)}(z)$ is continuous and nondecreasing. If $F\subset J_f$ is finite,	independence of the $V^a$ and Doob's $L^2$ inequality give
	$$
	\E_\kappa \left[
	\sup_{t\le T}
	\left|\sqrt{c_*}\sum_{a\in F}\Delta f(a)
	V^a_{L_t^{S(a)}(z)}\right|^2
	\right]
	\le 4c_*\sum_{a\in F}
	\bigl(\Delta f(a)\bigr)^2
	L_T^{S(a)}(z).
	$$
For a Brownian path on a finite time interval, the spatial local-time profile is continuous and vanishes outside the compact path range. It therefore has a finite supremum. This property holds for $\overline Y^{\,R}$ under $\mathbb Q_R$ by \eqref{eq:extended-Brownian}, and also under
$\mathbb P$ by equivalence of the measures.
It holds for $Y$ by localization: on $A_R$ the path agrees with $\overline Y^{\,R}$, and the events $A_R$ increase to the whole space, up to a null set, as the integer $R$ tends to infinity. Consequently, for either path under consideration,  the preceding bound is at most
	$$
	4c_*\left(\sup_{u\in\R}L_T^u(z)\right)
	\sum_{a\in F}\bigl(\Delta f(a)\bigr)^2.
	$$
    Since $f\in\mathrm{BV}(\mathbb R)$,
$\sum_{a\in J_f}|\Delta f(a)|<\infty$,
and hence
$\sum_{a\in J_f}(\Delta f(a))^2<\infty.$
For almost every original path $z$ under consideration,
$\sup_{y\in\mathbb R}L_T^y(z)<\infty$. Therefore the preceding maximal inequality shows that the finite partial sums defining $G$ and $G^R$, with $z$ held fixed, are Cauchy in
$L^2(\kappa;C([0,T]))$. Their limits have continuous paths. We use these limits to define $G$ and $G^R$ on the common product extension.

Finally, on $A_R$ the paths $Y$ and $\overline Y^{\,R}$ agree throughout $[0,T]$. Their occupation integrals and grid evaluations therefore agree, which gives $E_h=E_h^R$. Their local times also agree there: both processes have quadratic variation $t$, their occupation measures up to every time $t\le T$ coincide, and their continuous local-time profiles are the corresponding spatial densities. Since $G$ and $G^R$ use the same coordinate Brownian motions $V^a$, equality of these time changes gives $G=G^R$ on $A_R$.
\end{proof}

\begin{lemma}
	\label{lem:reduction-transfer}
	For every fixed $R\ge1$, every bounded
	$\mathcal F_T^W$-measurable random variable $H$,
	and every bounded continuous functional $\Phi$ on
	$C([0,T])$,
	\begin{equation}\label{eq:localized-stable}
		\E_{\mathbb P}[H\Phi(E_h^R)]
		\longrightarrow
		\widetilde{\E}_{\mathbb P}[H\Phi(G^R)]
		\qquad(h\downarrow0).
	\end{equation}
\end{lemma}

\begin{proof}
	By \eqref{eq:extended-Brownian},
	$\overline Y^{\,R}=Y_0+W^R$ is Brownian under
	$\mathbb Q_R$. Since $f_S \in\BV(\R)$, the Brownian case of
	Theorem~\ref{thm:main}, established in the
	preceding section for all BV integrands
	gives
	$$
	E_h^R\xrightarrow{\mathrm{st}}G^R
	\quad\text{under }\mathbb Q_R,
	$$
	relative to the Brownian filtration of $W^R$.
	The jump levels used in that result are $S(a)$;
	the coordinate Brownian motion indexed here by
	$a$ is the one associated with the level $S(a)$.
	
	To apply this stable convergence after changing the measure, start from
	$$
	\E_{\mathbb P}[H\Phi(E_h^R)]
	=\E_{\mathbb Q_R}[D_RH\Phi(E_h^R)].
	$$
The density $D_R$ may be unbounded. For $K>0$, however, $H(D_R\wedge K)$ is bounded and, by Lemma~\ref{lem:reduction-filtrations}, is $\mathcal F_T^{W^R}$-measurable. It is therefore 
an admissible test variable for the Brownian stable CLT. For fixed $K$ we obtain
	$$
	\E_{\mathbb Q_R}
	[H(D_R\wedge K)\Phi(E_h^R)]
	\longrightarrow
	\widetilde{\E}_{\mathbb Q_R}
	[H(D_R\wedge K)\Phi(G^R)].
	$$
	
	The error made by replacing $D_R$ with
	$D_R\wedge K$ on either side is bounded by
	$$
	\|H\|_\infty\|\Phi\|_\infty
	\E_{\mathbb Q_R}[(D_R-K)^+].
	$$
Since $D_R\ge0$ and $\E_{\mathbb Q_R}[D_R]=1$, this bound tends to zero as $K\to\infty$. We first let $h\downarrow0$ for fixed $K$ and then let $K\to\infty$. The density identity from Lemma~\ref{lem:reduction-common-extension}  converts the limiting expectation under
$\widetilde{\mathbb Q}_R$ into the one under $\widetilde{\mathbb P}$. This proves
	\eqref{eq:localized-stable}.
\end{proof}

\begin{lemma}
	\label{lem:reduction-remove-localization}
	Under $\mathbb P$, the processes $E_h$ converge
	stably in $C([0,T])$ to $G$ on the common
	extension $(\widetilde\Omega,
	\widetilde{\mathbb P})$.
\end{lemma}

\begin{proof}
	Fix $R$ and use the bounded,
	$\mathcal F_T^W$-measurable test variable
	$H\ind_{A_R}$ in
	Lemma~\ref{lem:reduction-transfer}. On $A_R$,
	\eqref{eq:localization-identities} gives
	$E_h=E_h^R$ and $G=G^R$. Splitting both
	expectations into their parts on $A_R$ and
	$A_R^c$ yields
	\begin{align*}
		&\left|
		\E_{\mathbb P}[H\Phi(E_h)]
		-\widetilde{\E}_{\mathbb P}[H\Phi(G)]
		\right|\\
		&\quad\le
		\left|
		\E_{\mathbb P}[H\ind_{A_R}\Phi(E_h^R)]
		-\widetilde{\E}_{\mathbb P}
		[H\ind_{A_R}\Phi(G^R)]
		\right| 
		+2\|H\|_\infty\|\Phi\|_\infty
		\mathbb P(A_R^c).
	\end{align*}
	For fixed $R$, the first term tends to zero
	as $h\downarrow0$ by
	\eqref{eq:localized-stable}. The path $Y$ is
	continuous and nonexplosive, so its range
	on $[0,T]$ is compact almost surely. Hence
	$$
	\mathbb P(A_R^c)
	=\mathbb P\left(
	\sup_{t\le T}|Y_t|\ge R
	\right)
	\longrightarrow0
	\qquad(R\to\infty).
	$$
	Taking the two limits in this order proves the
	test-function criterion for stable convergence
	of $E_h$ to $G$.
\end{proof}

\begin{lemma}
	\label{lem:reduction-local-time}
	For all $a\in\R,\ 0\le t\le T$, it holds that 
	\begin{equation}\label{eq:lttransform}
		L_t^{S(a)}(Y)
		=\frac{L_t^a(X)}{\sigma(a)}.
	\end{equation}
In particular, on the common extension and with the same auxiliary
Brownian motions $(V^a)_{a\in J_f}$, the process $G$ defined above
coincides with the process $Z$ in Theorem~\ref{thm:main}:
\[
G_t
 =\sqrt{c_*}\sum_{a\in J_f}\Delta f(a)
   V^a_{L_t^{S(a)}(Y)}
 =\sqrt{c_*}\sum_{a\in J_f}\Delta f(a)
   V^a_{L_t^a(X)/\sigma(a)}
 =Z_t,\qquad 0\le t\le T.
\]
\end{lemma}

\begin{proof}
	The quadratic variations satisfy
	$$
	\mathrm d\langle X\rangle_s
	=\sigma(X_s)^2\,\mathrm ds,
	\qquad
	\mathrm d\langle Y\rangle_s
	=\bigl(S'(X_s)\sigma(X_s)\bigr)^2
	\mathrm ds
	=\mathrm ds.
	$$
	Let $\varphi$ be a bounded nonnegative Borel
	function. The occupation-density formula for
	$X$ gives
	\begin{align*}
		\int_0^t\varphi(Y_s)\,\mathrm ds
		&=\int_0^t
		\frac{\varphi(S(X_s))}{\sigma(X_s)^2}
		\,\mathrm d\langle X\rangle_s=\int_{\R}\varphi(S(x))
		\frac{L_t^x(X)}{\sigma(x)^2}\,
		\mathrm dx.
	\end{align*}
	Make the change of variables $y=S(x)$.
	Since $\mathrm dy=\mathrm dx/\sigma(x)$,
	the last expression becomes
	$$
	\int_{\R}\varphi(y)
	\frac{L_t^{S^{-1}(y)}(X)}
	{\sigma(S^{-1}(y))}\,
	\mathrm dy.
	$$
	The occupation-density formula for $Y$
	gives another expression for the same
	left-hand side:
	$$
	\int_0^t\varphi(Y_s)\,\mathrm ds
	=\int_{\R}\varphi(y)L_t^y(Y)\,
	\mathrm dy.
	$$
	Thus the two spatial densities agree
	Lebesgue-almost everywhere. For each
	rational $t$, their continuous versions
	agree at every spatial level, since
	continuous functions equal almost
	everywhere must be equal everywhere.
	Continuity in time extends the identity
	to every $t\in[0,T]$. Taking $y=S(a)$
	gives \eqref{eq:lttransform}.
\end{proof}

We can  now  finish the proof. By \eqref{eq:transformed-error}, the normalized
error for $(f,X)$ is $E_h$. By
Lemma~\ref{lem:reduction-remove-localization},
it converges stably to $G$. The jump identities
\eqref{eq:variation-and-jumps} and the local-time
identity \eqref{eq:lttransform} rewrite this limit as
$$
h^{-3/4}
\{A^h_\cdot(f;X)-I_\cdot(f;X)\}
\xrightarrow{\mathrm{st}}
\sqrt{c_*}
\sum_{a\in J_f}\Delta f(a)\,
V^a_{\,L_\cdot^a(X)/\sigma(a)}.
$$
Under $\widetilde{\mathbb P}$, the $V^a$ are independent of one another and of
$\mathcal F_T^W$. Conditionally on the original path, the limit is centered Gaussian. Independence of the auxiliary Brownian motions and monotonicity of local time give its conditional covariance:
$$
\widetilde{\E}_{\mathbb P}
[G_sG_t\mid\mathcal F_T^W]
=
c_*\sum_{a\in J_f}
\bigl(\Delta f(a)\bigr)^2
\frac{L_{s\wedge t}^a(X)}
{\sigma(a)}.
$$
These are \eqref{eq:main} and \eqref{eq:cov}. If the normalization is written as $n^{3/4}$ rather than
$h^{-3/4}$, use $h=T/n$ and $n^{3/4}=T^{3/4}h^{-3/4}$.

\section*{Acknowlegment}
H-L Ngo and N.K Tran were supported by the Vietnam National Foundation for Science and Technology Development (NAFOSTED) under the grant number NAFOSTED-TT-NCB-DL-2026-002. A. Kebaier was benefited from the support of the ``Chair Risques Financiers", under the aegis of Fondation du Risque, in partnership with \'Ecole Polytechnique, \'Ecole Nationale des Ponts et Chaussées, Sorbonne Université and Soci\'et\'e G\'en\'erale.

\end{document}